\documentclass[11pt]{amsart}
\usepackage[margin=1.15in]{geometry}
\usepackage{amsmath,amssymb,amsthm,booktabs,enumitem}
\usepackage{microtype}
\usepackage{setspace}
\usepackage[colorlinks=true,linkcolor=blue,citecolor=blue,urlcolor=blue]{hyperref}

\newtheorem{theorem}{Theorem}[section]
\newtheorem{lemma}[theorem]{Lemma}
\newtheorem{proposition}[theorem]{Proposition}
\newtheorem{corollary}[theorem]{Corollary}
\newtheorem{conjecture}[theorem]{Conjecture}
\theoremstyle{definition}
\newtheorem{definition}[theorem]{Definition}
\newtheorem{example}[theorem]{Example}
\newtheorem{remark}[theorem]{Remark}

\newcommand{\ii}{\mathrm{i}}
\newcommand{\one}{\mathbf{1}}
\newcommand{\Real}{\operatorname{Re}}
\newcommand{\Imag}{\operatorname{Im}}
\newcommand{\adj}{\operatorname{adj}}
\newcommand{\spec}{\operatorname{spec}}
\newcommand{\tr}{\operatorname{tr}}
\newcommand{\Z}{\mathbb{Z}}
\newcommand{\dom}{\Rightarrow}

\title[Hermitian spectra and determinants]{Hermitian Spectra and Determinants of Tournaments}
\author{Gopinath Sahoo}
\address{Department of Mathematics, School of Engineering and Applied Sciences, Bennett University, Greater Noida, India 201310}
\email{sahoo.gopi@gmail.com}
\date{\today}

\begin{document}

\begin{abstract}
Let $T$ be a tournament on $n$ vertices. The Hermitian matrix $A(T)$ is considered, where the $(u,v)$ entry is $1+\ii$ when $u\to v$, is $1-\ii$ when $v\to u$, and is $0$ on the diagonal; equivalently, $A=J-I+\ii S$, where $S$ is the skew-symmetric adjacency matrix of $T$. Up to the factor $\sqrt2$, this is the Hermitian adjacency matrix associated with the eighth root of unity $e^{\ii\pi/4}$, scaled so that all entries lie in $\Z[\ii]$.

For the transitive tournament $T_n$, a closed form for the characteristic polynomial, an explicit eigenbasis, the spectrum $\cot\frac{(4\ell+1)\pi}{4n}-1$, and a formula for $\det A(T_n)$ are obtained. For general tournaments, $A(T)$ is shown to be nonsingular whenever $n\not\equiv1\pmod 4$, the exact power of $2$ dividing $\det A(T)$ is determined, and the minimum nonzero value of $|\det A(T)|$ is identified for each $n$. Several structured families (regular, circulant, doubly regular, and the simple upset tournament) admit closed spectral and determinant formulas.

The largest eigenvalue satisfies $\lambda_1(T)\ge n-1$, with equality precisely for regular tournaments, and $\min_T\lambda_1(T)$ is determined for all $n\not\equiv0\pmod4$, as well as for $n=4$ and (by computation) $n=8$. A switching operation across a dominating cut yields a unitary similarity of $A(T)$ and produces cospectral, nonisomorphic tournaments that are not converses. An upper bound $\lambda_1(T)<\sqrt2\,(n-1)$ is proved, and it is conjectured that $T_n$ maximises $\lambda_1$; this is verified exhaustively for $n\le7$ and supported numerically for $n\le16$.
\end{abstract}

\maketitle

\section{Introduction}

A \emph{tournament} is an orientation of a complete graph. Spectral questions for tournaments are commonly approached through either the $0/1$ adjacency matrix (whose eigenvalues are typically complex) or the skew-symmetric matrix $S=[s_{uv}]$, where $s_{uv}=1$ if $u\to v$ and $s_{uv}=-1$ if $v\to u$; then $\ii S$ is Hermitian. Hermitian adjacency matrices for digraphs and mixed graphs were introduced by Guo and Mohar \cite{GuoMohar} and independently by Liu and Li \cite{LiuLi}. For tournaments, their definition coincides with $\ii S$. Mohar \cite{Mohar20} subsequently replaced $\ii$ by other roots of unity, and Akbari, Aloni, Levit, Mohar and Xia \cite{AALMX} explored related variants. These constructions sit naturally in the setting of complex unit gain graphs \cite{Reff}. A different but related Hermitian representation---the \emph{complex adjacency matrix}---was studied for digraphs in \cite{SahooCAD}, and for multidigraphs in \cite{BarikSahooMulti}.

The eighth root $e^{\ii\pi/4}$ is used here; equivalently, the unnormalised version of the corresponding Hermitian adjacency matrix is considered:
\[
A=A(T)=(J-I)+\ii S,\qquad a_{uv}=\begin{cases}1+\ii,&u\to v,\\ 1-\ii,&v\to u,\\ 0,&u=v.
\end{cases}
\]
The underlying idea is the same as in the unit-modulus normalisation, but the off-diagonal entries are not divided by $1/\sqrt2$ in order to simplify calculations. This choice has two convenient consequences. First, all entries lie in $\Z[\ii]$, so $\chi_T(\lambda)=\det(\lambda I-A(T))$ has integer coefficients and $\det A(T)\in\Z$, enabling arithmetic arguments (Section~\ref{sec:det}). Second, the real part $J-I$ is the adjacency matrix of the complete graph, so the interaction with the all-ones vector is particularly transparent. The eigenvalues of $A(T)$ are denoted by $\lambda_1\ge\cdots\ge\lambda_n$.

A central open question, Conjecture~\ref{conj:ext}, asks whether the transitive tournament maximises $\lambda_1$. This is the analogue for $A$ of the theorem of Gregory, Kirkland and Shader \cite{GKS}, who used Pick's inequality to show that the spectral radius of $S$ is largest for the transitive tournament (see also \cite[Lemma~12]{GKLV}). The additional term $J-I$ makes the extremal problem more delicate in the present setting.

\medskip
\noindent\textbf{Results.}
\begin{itemize}[leftmargin=1.5em,itemsep=2pt]
\item Section~\ref{sec:prelim} records basic identities, proves $\lambda_1\ge n-1$ (with a refinement involving the score vector), and establishes a switching lemma: if $X\dom Y$, then reversing all arcs between $X$ and $Y$ yields a unitary similarity of $A$. Diagonal unitary similarities between tournament matrices are also characterised.
\item Section~\ref{sec:trans} treats the transitive tournament $T_n$: $\chi_{T_n}(\lambda)$ is computed, the spectrum is described, explicit eigenvectors are given, and a closed formula for $\det A(T_n)$ is obtained.
\item Section~\ref{sec:det} shows that $A(T)$ is nonsingular whenever $n\not\equiv1\pmod4$, determines the exact $2$-adic valuation of $\det A(T)$, and identifies the smallest nonzero value of $|\det A(T)|$ for each $n$.
\item Section~\ref{sec:reg} gives closed spectral formulas for regular, circulant and doubly regular tournaments.
\item Section~\ref{sec:almost} determines the minimum of $\lambda_1$ for odd $n$, for $n\equiv2\pmod4$, and for $n=4$ and $n=8$.
\item Section~\ref{sec:upset} analyses the simple upset tournament.
\item Section~\ref{sec:cospec} constructs cospectral tournaments by rotating strong components and includes a census for $n\le6$.
\item Section~\ref{sec:extremal} proves $\lambda_1<\sqrt2\,(n-1)$, develops a variational viewpoint on $\max_T\lambda_1(T)$, and discusses Conjecture~\ref{conj:ext} together with computational evidence.
\end{itemize}
Section~\ref{sec:comp} describes the computations and lists open problems.

\medskip
\noindent\textbf{Notation.} Throughout, $\ii=\sqrt{-1}$, $I$ denotes the identity matrix, $J$ the all-ones matrix, and $\one$ the all-ones vector (of the appropriate dimension). For a complex number $z$, $\Real z$ and $\Imag z$ denote its real and imaginary parts and $\bar z$ its complex conjugate. For a matrix $M$, $M^{\top}$ denotes the transpose and $M^*$ the conjugate transpose; vectors are columns and $|x|$ denotes the Euclidean norm. For disjoint vertex sets $X$ and $Y$, the relation $X\dom Y$ means that every vertex of $X$ dominates every vertex of $Y$.

\section{Preliminaries}\label{sec:prelim}

Throughout, $T$ is a tournament on the vertex set $\{1,\dots,n\}$ with skew-symmetric matrix $S$. The \emph{score} $s_p$ of a vertex $p$ is its out-degree, and $d=S\one$ is the \emph{score excess} vector, $d_p=2s_p-(n-1)$. Note that $\one^{\top}d=0$ and $d_p\equiv n-1\pmod2$. For disjoint vertex sets write $X\dom Y$ if every vertex of $X$ dominates every vertex of $Y$. The abbreviations $\alpha=1+\ii$ and $\beta=1-\ii=\bar\alpha$ are used, and $\alpha\beta=2$, $\beta/\alpha=-\ii$ and $\alpha^3+\beta^3=-4$ are recorded. Standard facts on tournaments are in \cite{Moon}, and on Hermitian matrices (Rayleigh quotients, interlacing) in \cite{HJ}.

\begin{lemma}\label{lem:basic}
\begin{enumerate}[label=(\alph*),leftmargin=2em]
\item $A$ is Hermitian, $\tr A=0$ and $\tr A^2=2n(n-1)$; thus $\sum_j\lambda_j=0$ and $\sum_j\lambda_j^2=2n(n-1)$.
\item If $T^{\mathrm{op}}$ is the converse of $T$ (all arcs reversed), then $A(T^{\mathrm{op}})=\overline{A(T)}=A(T)^{\top}$, so $T$ and $T^{\mathrm{op}}$ are cospectral.
\item $A\one=(n-1)\one+\ii d$.
\item $\tr A^3=12\bigl(\binom n3-2c_3\bigr)=12\bigl(2\sum_p\binom{s_p}{2}-\binom n3\bigr)$, where $c_3$ is the number of directed $3$-cycles of $T$.
\item With $\mu=\lambda+1$ one has $\chi_T(\lambda)=\det(\mu I-\ii S)-\one^{\top}\adj(\mu I-\ii S)\one$.
\end{enumerate}
\end{lemma}

\begin{proof}
(a) Every off-diagonal entry has squared modulus $2$. (b) Reversing all arcs replaces $S$ by $-S$. (c) Use $J\one=n\one$ and $S\one=d$. (d) Only triples of distinct vertices contribute to $\tr A^3$. For a $3$-set $\{u,v,w\}$ the six orderings give the three rotations of $P=a_{uv}a_{vw}a_{wu}$ and of $\bar P$, so the $3$-set contributes $6\Real P$. If the triple is transitive, $P$ is $\alpha^2\beta=2\alpha$ or its conjugate, so $6\Real P=12$; if it is a directed cycle, $P=\alpha^3=-2+2\ii$ or its conjugate, so $6\Real P=-12$. Finally $c_3=\binom n3-\sum_p\binom{s_p}{2}$, because a transitive triple has exactly one vertex that beats the other two. (e) $\lambda I-A=\mu I-\ii S-\one\one^{\top}$, and $\det(M-\one\one^{\top})=\det M-\one^{\top}\adj(M)\one$ for every square matrix $M$.
\end{proof}

\begin{lemma}\label{lem:toeplitz}
Let $M_n(a;b,c)$ denote the $n\times n$ matrix with diagonal entries $a$, all entries above the diagonal equal to $b$ and all entries below it equal to $c$, where $b\ne c$. Then
\[
\det M_n(a;b,c)=\frac{b(a-c)^n-c(a-b)^n}{b-c},\qquad
\one^{\top}\adj\bigl(M_n(a;b,c)\bigr)\one=\frac{(a-c)^n-(a-b)^n}{b-c}.
\]
\end{lemma}

\begin{proof}
Put $M=M_n(a;b,c)$ and $\sigma=\one^{\top}\adj(M)\one$. The function $t\mapsto\det(M+tJ)$ is affine, equal to $\det M+t\sigma$. For $t=-c$ the matrix $M+tJ$ is upper triangular with diagonal $a-c$, and for $t=-b$ it is lower triangular with diagonal $a-b$. Hence $\det M-c\sigma=(a-c)^n$ and $\det M-b\sigma=(a-b)^n$; solving these two equations gives both formulas.
\end{proof}

\begin{proposition}\label{prop:l1}
For every tournament, $\lambda_1(T)\ge n-1$, with equality if and only if $T$ is regular. If $T$ is not regular, then
\begin{equation}\label{eq:l1bound}
\lambda_1(T)\ \ge\ \tfrac12\Bigl(n-2+\sqrt{n^2+4\,|d|^2/n}\Bigr)\ >\ n-1,
\end{equation}
and equality holds in \eqref{eq:l1bound} if and only if $Sd=-\frac{|d|^2}{n}\one$. For every tournament, $\lambda_n(T)\le\frac12\bigl(n-2-\sqrt{n^2+4|d|^2/n}\bigr)$.
\end{proposition}

\begin{proof}
Since $\one^{\top}S\one=0$, the Rayleigh quotient of $\one$ is $n-1$, so $\lambda_1\ge n-1$. If equality holds, $\one$ maximises the Rayleigh quotient and is therefore an eigenvector, and Lemma~\ref{lem:basic}(c) forces $d=0$. Conversely, let $d=0$. Then $\one$ is an eigenvector with eigenvalue $n-1$, and $\one^{\perp}$ is invariant. For $x\perp\one$ one has $Ax=-x+\ii Sx$, so $x^*Ax\le(\rho(S)-1)|x|^2$. The nonzero eigenvalues of the real skew-symmetric matrix $S$ come in pairs $\pm\ii\mu$, whence $2\rho(S)^2\le\|S\|_F^2=n(n-1)$ and $\rho(S)<n$. Thus all eigenvalues on $\one^\perp$ are smaller than $n-1$.

Now let $d\ne0$. The vectors $y_1=\one/\sqrt n$ and $y_2=d/|d|$ are orthonormal. Using $\one^{\top}d=0$, $d^{\top}Sd=0$, $A\one=(n-1)\one+\ii d$ and $\one^{\top}Ad=\ii\,\one^{\top}Sd=-\ii|d|^2$, the compression of $A$ to $W=\operatorname{span}\{y_1,y_2\}$ is
\[
C=\begin{pmatrix} n-1&-\ii\delta\\ \ii\delta&-1\end{pmatrix},\qquad \delta^2=|d|^2/n,
\]
with eigenvalues $\frac12\bigl(n-2\pm\sqrt{n^2+4\delta^2}\bigr)$. Cauchy interlacing gives $\lambda_1(A)\ge\lambda_1(C)$ and $\lambda_n(A)\le\lambda_2(C)$, which proves \eqref{eq:l1bound} and the bound on $\lambda_n$.

Suppose $\lambda_1(A)=\lambda_1(C)$. A top eigenvector $c_1y_1+c_2y_2$ of $C$ has $c_2\ne0$ (because $\delta\ne0$), and it maximises the Rayleigh quotient of $A$, so it is an eigenvector of $A$. Since $A\one\in W$ and $Ad=-d+\ii Sd$, this forces $Sd\in W$. Writing $Sd=a\one+bd$, the relation $d^{\top}Sd=0$ gives $b=0$, and $\one^{\top}Sd=-|d|^2$ gives $a=-\delta^2$.

Conversely, suppose $Sd=-\delta^2\one$. Then $W$ is $A$-invariant, $A|_W$ has matrix $C$, and $W^{\perp}$ is invariant too. Every $x\in W^\perp$ is orthogonal to $\one$, so as above $x^*Ax\le(\rho(S)-1)|x|^2<(n-1)|x|^2<\lambda_1(C)|x|^2$. Hence $\lambda_1(A)=\lambda_1(C)$.
\end{proof}

The next observation is used in Sections~\ref{sec:trans} and~\ref{sec:cospec}.

\begin{proposition}[switching]\label{prop:switch}
Let $V=X\sqcup Y$ with $X\dom Y$ in $T$, and let $T'$ be obtained from $T$ by reversing every arc between $X$ and $Y$ (so $Y\dom X$ in $T'$). If $D$ is the diagonal matrix with $D_{uu}=1$ for $u\in X$ and $D_{uu}=\ii$ for $u\in Y$, then
\[
D\,A(T)\,D^{*}=A(T').
\]
In particular $T$ and $T'$ are cospectral. Conversely, if $D$ is a diagonal unitary matrix with $DA(T)D^*=A(T')$ for tournaments $T\ne T'$, then up to a scalar factor $D$ has this form for some partition with $X\dom Y$ in $T$.
\end{proposition}

\begin{proof}
Entries inside $X$ or inside $Y$ are unchanged. For $x\in X$, $y\in Y$ the entry $a_{xy}=\alpha$ is multiplied by $\bar\ii=-\ii$ and becomes $-\ii\alpha=\beta$, while $a_{yx}=\beta$ becomes $\ii\beta=\alpha$. For the converse, write $D=\operatorname{diag}(d_u)$ with $|d_u|=1$. Each product $d_ua_{uv}\bar d_v$ must lie in $\{\alpha,\beta\}$, so $d_u/d_v\in\{1,\ii,-\ii\}$ for all $u\ne v$. If $D$ took three distinct values, then after scaling they would be $1$, $\ii$ and $-\ii$, and the ratio of the last two is $-1$, which is not allowed. Since $T\neq T'$, $D$ is not scalar, so after scaling it takes the value $1$ on a set $X$ and a single value $\ii$ or $-\ii$ on the complement. If the value is $\ii$, the computation above shows that the condition holds exactly when every arc between the two sets goes from $X$ to $Y$; the value $-\ii$ is the same with the roles of $X$ and $Y$ exchanged.
\end{proof}

\section{The transitive tournament}\label{sec:trans}

Let $T_n$ be the transitive tournament with $i\to j$ if and only if $i<j$. Then $A(T_n)$ has every entry above the diagonal equal to $\alpha$ and every entry below it equal to $\beta$.

\begin{theorem}\label{thm:trans}
Let $z=\lambda+1+\ii$.
\begin{enumerate}[label=(\alph*),leftmargin=2em]
\item For real $\lambda$, $\chi_{T_n}(\lambda)=-\Imag\bigl[(1-\ii)\,z^{n}\bigr]$ and $\one^{\top}\adj(\lambda I-A(T_n))\one=\Imag(z^n)$.
\item The eigenvalues of $A(T_n)$ are simple and equal to
\[
\cot\frac{(4\ell+1)\pi}{4n}-1,\qquad \ell=0,1,\dots,n-1 .
\]
In particular $\lambda_1(T_n)=\cot\frac{\pi}{4n}-1=\frac{4n}{\pi}-1+O(1/n)$.
\item $\det A(T_n)=(-1)^{n+1}\,2^{(n+1)/2}\sin\dfrac{(n-1)\pi}{4}$. Explicitly, $|\det A(T_n)|=2^{n/2}$ for even $n$, $2^{(n+1)/2}$ for $n\equiv3\pmod 4$, and $0$ for $n\equiv1\pmod4$.
\item $A(T_n)$ is singular if and only if $n\equiv1\pmod4$; in that case $0$ is a simple eigenvalue, namely the one with $\ell=(n-1)/4$.
\end{enumerate}
\end{theorem}

\begin{proof}
(a) Since $\lambda I-A(T_n)=M_n(\lambda;-\alpha,-\beta)$, Lemma~\ref{lem:toeplitz} gives
$\chi_{T_n}(\lambda)=\bigl(\beta(\lambda+\alpha)^n-\alpha(\lambda+\beta)^n\bigr)/(\beta-\alpha)$. For real $\lambda$ one has $\lambda+\alpha=z$ and $\lambda+\beta=\bar z$, so the numerator equals $2\ii\,\Imag(\beta z^n)$, while $\beta-\alpha=-2\ii$. The second formula comes from the second half of Lemma~\ref{lem:toeplitz} in the same way.

(b) Write $z=\rho e^{\ii\theta}$. Since $\Imag z=1$, it follows that $0<\theta<\pi$ and $\lambda=\Real z-1=\cot\theta-1$. As $1-\ii=\sqrt2\,e^{-\ii\pi/4}$, the equation $\chi_{T_n}(\lambda)=0$ becomes $\sin(n\theta-\pi/4)=0$, that is, $\theta=\frac{(4\ell+1)\pi}{4n}$; the values $\ell=0,\dots,n-1$ are exactly those with $0<\theta<\pi$. Since $\cot$ is injective on $(0,\pi)$, these are $n$ distinct roots of a monic polynomial of degree $n$. The asymptotic form follows from $\cot x=1/x-x/3+O(x^3)$.

(c) One has $\det A=(-1)^n\chi_{T_n}(0)$ and $\chi_{T_n}(0)=-\Imag[(1-\ii)(1+\ii)^n]=-2\Imag(1+\ii)^{n-1}=-2^{(n+1)/2}\sin\frac{(n-1)\pi}4$. The explicit values follow by evaluating the sine.

(d) By (b), an eigenvalue vanishes exactly when $\cot\theta_\ell=1$, i.e.\ $\theta_\ell=\pi/4$, i.e.\ $4\ell+1=n$.
\end{proof}

The eigenvectors of $A(T_n)$ can also be written down.

\begin{proposition}\label{prop:transvec}
For $j=1,\dots,n$ put $\zeta_j=e^{\ii(4j-1)\pi/(2n)}$, so that $\zeta_j^n=-\ii$. The vector $x^{(j)}=(\zeta_j,\zeta_j^2,\dots,\zeta_j^n)^{\top}$ is an eigenvector of $A(T_n)$ with eigenvalue
\[
(1+\ii)\sum_{k=1}^{n-1}\zeta_j^k=\cot\theta-1,\qquad \theta=\frac{(4(n-j)+1)\pi}{4n}.
\]
In particular the eigenvector for $\lambda_1(T_n)$ is $x^{(n)}$, with $\zeta_n=e^{-\ii\pi/(2n)}$; all of its entries have the same modulus, and their arguments decrease in steps of $\pi/(2n)$, filling an arc of length $\frac{(n-1)\pi}{2n}<\frac\pi2$.
\end{proposition}

\begin{proof}
Write $\zeta=\zeta_j$. Since $\beta=-\ii\alpha=\zeta^n\alpha$,
\[
(Ax^{(j)})_p=\alpha\sum_{q=p+1}^{n}\zeta^q+\beta\sum_{q=1}^{p-1}\zeta^q
=\alpha\Bigl(\sum_{q=p+1}^{n}\zeta^q+\sum_{q=1}^{p-1}\zeta^{q+n}\Bigr)
=\alpha\,\zeta^p\sum_{k=1}^{n-1}\zeta^k .
\]
To identify the eigenvalue, put $\zeta=e^{-2\ii\theta}$; then $\theta=\frac{(4(n-j)+1)\pi}{4n}$ modulo $\pi$. Summing the geometric series and using $\zeta^n=-\ii$ gives $\sum_{k=1}^{n-1}\zeta^k=(\zeta+\ii)/(1-\zeta)$, and
\[
(1+\ii)\frac{\zeta+\ii}{1-\zeta}=(1+\ii)\frac{e^{-\ii\theta}+\ii e^{\ii\theta}}{2\ii\sin\theta}=\frac{(1+\ii)^2(\cos\theta-\sin\theta)}{2\ii\sin\theta}=\cot\theta-1 .
\]
For $j=n$ this gives $\theta=\pi/(4n)$, the top eigenvalue.
\end{proof}

\begin{remark}\label{rem:skewcirc}
Proposition~\ref{prop:transvec} says that $A(T_n)$ is a $(-\ii)$-circulant matrix in the sense of \cite{Davis}: each row is the previous one shifted to the right, with the entry that wraps around multiplied by $\beta/\alpha=-\ii$. Equivalently, $A(T_n)$ commutes with the unitary $U$ defined by $(Ux)_1=\ii x_n$ and $(Ux)_{q+1}=x_q$, which satisfies $U^n=\ii I$; the vectors $x^{(j)}$ are the eigenvectors of $U$. This symmetry is an instance of Proposition~\ref{prop:switch}: moving the sink of $T_n$ to the top by switching produces $T_n$ again, relabelled cyclically. Guo and Mohar \cite{GuoMohar} used the analogous skew-circulant structure to compute the spectrum of $\ii S(T_n)$.
\end{remark}

\section{Determinants of arbitrary tournaments}\label{sec:det}

Let $\varpi=1+\ii$, a prime of $\Z[\ii]$ with $\varpi^2=2\ii$, and let $v_\varpi$ be the corresponding valuation. For a rational integer $m$ one has $v_\varpi(m)=2v_2(m)$.

\begin{theorem}\label{thm:det}
For every tournament $T$ on $n$ vertices, $\det A(T)$ is an integer, and:
\begin{enumerate}[label=(\alph*),leftmargin=2em]
\item if $n$ is even, $\det A(T)=2^{n/2}\cdot(\text{odd integer})$;
\item if $n\equiv3\pmod4$, $\det A(T)=2^{(n+1)/2}\cdot(\text{odd integer})$;
\item if $n\equiv1\pmod4$, $2^{(n+3)/2}$ divides $\det A(T)$, and $\det A(T)=0$ can occur.
\end{enumerate}
In particular, $A(T)$ is nonsingular whenever $n\not\equiv1\pmod4$.
\end{theorem}

\begin{proof}
The determinant of a Hermitian matrix is real, and here it lies in $\Z[\ii]$, so it is an integer. Let $B=\varpi^{-1}A$. Then $B_{uv}=1$ if $u\to v$, and $B_{uv}=\beta/\alpha=-\ii=1-\varpi$ if $v\to u$. Hence
\[
B=X-\varpi N,\qquad X=J-I,
\]
where $N$ is the $0/1$ adjacency matrix of $T^{\mathrm{op}}$; note that $\one^{\top}N\one=\binom n2$. Expanding $\det(X-\varpi N)$ as a polynomial in $\varpi$ with integer coefficients, one obtains $\det B\equiv\det X-\varpi\,\tr(\adj(X)N)\pmod{\varpi^2}$. Since $\det X=(-1)^{n-1}(n-1)$ and $\adj X=(-1)^{n-1}\bigl(J-(n-1)I\bigr)$, and $\tr N=0$, this reads
\[
\det B\equiv(-1)^{n-1}\Bigl[(n-1)-\varpi\tbinom n2\Bigr]\pmod{\varpi^2}.
\]
If $n$ is even, $n-1$ is odd, hence a unit modulo $\varpi$, so $v_\varpi(\det B)=0$ and $v_\varpi(\det A)=n$, i.e.\ $v_2(\det A)=n/2$.
If $n$ is odd, then $\varpi^2\mid n-1$. When $n\equiv3\pmod4$, $\binom n2$ is odd, so $v_\varpi(\det B)=1$ and $v_2(\det A)=(n+1)/2$. When $n\equiv1\pmod4$, $\binom n2$ is even and $\varpi^2\mid\det B$. If $\det A\neq0$, then $v_\varpi(\det A)=n+v_\varpi(\det B)$ is even while $n$ is odd, so $v_\varpi(\det B)\ge3$ and $v_2(\det A)\ge(n+3)/2$. Singular examples are given by $T_n$ (Theorem~\ref{thm:trans}).
\end{proof}

Parts (a) and (b) give the exact power of $2$ for every tournament, and the bound in (c) is attained. Together with the closed formulas for $T_n$ (Theorem~\ref{thm:trans}) and the simple upset tournament $U_n$ (Proposition~\ref{prop:upsetdet} below) this yields the smallest possible nonzero determinant.

\begin{corollary}\label{cor:mindet}
Let $T$ be a tournament on $n\ge3$ vertices with $\det A(T)\ne0$. Then
\[
|\det A(T)|\ \ge\ \begin{cases}2^{n/2},& n \text{ even},\\ 2^{(n+1)/2},& n\equiv3\pmod 4,\\ 2^{(n+3)/2},& n\equiv1\pmod 4.\end{cases}
\]
The bound is attained by $T_n$ when $n$ is even or $n\equiv3\pmod4$, and by $U_n$ when $n\equiv1,2,3\pmod4$.
\end{corollary}

\begin{corollary}\label{cor:sing}
Every tournament of order $n\not\equiv1\pmod4$ is nonsingular. For each $n\equiv1\pmod4$ there are singular tournaments (for instance $T_n$) and nonsingular ones (for instance $U_n$, or the rotational tournament $R_n$ of Corollary~\ref{cor:rot}).
\end{corollary}

\begin{example}\label{ex:n5}
For $n=5$ the determinants that occur are $-32,-16,0,32$, and $240$ of the $1024$ labelled $5$-tournaments are singular. Up to isomorphism there are exactly two singular $5$-tournaments: $T_5$, and the strong tournament obtained from $T_5$ by reversing the arcs $1\to4$ and $2\to5$, whose characteristic polynomial is $\lambda(\lambda^2+2\lambda-6)(\lambda^2-2\lambda-10)$. Both have trivial automorphism group, which accounts for $2\cdot5!=240$.
\end{example}

\section{Regular, circulant and doubly regular tournaments}\label{sec:reg}

\begin{theorem}\label{thm:reg}
Let $T$ be a regular tournament of order $n=2k+1$. Then
\[
(\lambda+1)\,\chi_T(\lambda)=(\lambda+1-n)\det\bigl((\lambda+1)I-\ii S\bigr).
\]
Consequently, if the eigenvalues of $\ii S$ are $0,\pm\mu_1,\dots,\pm\mu_k$ with $\mu_j\ge0$, then
\[
\spec A(T)=\{n-1\}\cup\{-1\pm\mu_j:\ 1\le j\le k\},
\]
and $n-1$ is a simple eigenvalue. If $\lambda\ne n-1$ is an eigenvalue with eigenvector $x$, then $-2-\lambda$ is an eigenvalue of the same multiplicity, with eigenvector $\bar x$.
\end{theorem}

\begin{proof}
Since $S\one=0$, one has $(\mu I-\ii S)\one=\mu\one$ and therefore $\adj(\mu I-\ii S)\one=\mu^{-1}\det(\mu I-\ii S)\,\one$. Lemma~\ref{lem:basic}(e) gives $\chi_T(\lambda)=\det(\mu I-\ii S)(1-n/\mu)$ with $\mu=\lambda+1$, which is the first identity. The real skew-symmetric matrix $S$ has spectrum symmetric about $0$, and $0$ is an eigenvalue of $\ii S$ (with eigenvector $\one$), so dividing out one factor $\mu$ gives the spectrum. From $2\sum_j\mu_j^2=\|S\|_F^2=n(n-1)$ it follows that $\mu_j<n$, so $-1+\mu_j<n-1$ and $n-1$ is simple. Finally, if $Ax=\lambda x$ and $\lambda\neq n-1$, then $x\perp\one$ and $\ii Sx=(\lambda+1)x$; conjugating gives $\ii S\bar x=-(\lambda+1)\bar x$, so $A\bar x=(-2-\lambda)\bar x$. Conjugation is a bijection between the two eigenspaces.
\end{proof}

\begin{theorem}\label{thm:circ}
Let $n$ be odd and let $\Sigma\subset\Z_n\setminus\{0\}$ satisfy $\Sigma\sqcup(-\Sigma)=\Z_n\setminus\{0\}$. Let $T=\mathrm{Cay}(\Z_n,\Sigma)$, with $u\to v$ if and only if $v-u\in\Sigma$. With $\omega_t=e^{2\pi\ii t/n}$, the eigenvalues of $A(T)$ are
\[
\lambda_t=\sum_{s\in\Sigma}\bigl[(1+\ii)\omega_t^s+(1-\ii)\omega_t^{-s}\bigr]=2\sum_{s\in\Sigma}\Bigl[\cos\tfrac{2\pi ts}{n}-\sin\tfrac{2\pi ts}{n}\Bigr],\qquad t\in\Z_n,
\]
and $\lambda_0=n-1$, $\lambda_{-t}=-2-\lambda_t$ for $t\ne0$.
\end{theorem}

\begin{proof}
$A$ is the circulant matrix whose first row has $1+\ii$ in the positions $s\in\Sigma$ and $1-\ii$ in the positions $-s$, so its eigenvectors are $(\omega_t^v)_{v\in\Z_n}$. For $t\neq0$, $\lambda_t+\lambda_{-t}=4\sum_{s\in\Sigma}\cos\frac{2\pi ts}{n}=2\sum_{s\ne0}\cos\frac{2\pi ts}n=-2$.
\end{proof}

\begin{corollary}[rotational tournament]\label{cor:rot}
Let $n=2k+1$ and $R_n=\mathrm{Cay}(\Z_n,\{1,\dots,k\})$. Then
\begin{enumerate}[label=(\alph*),leftmargin=2em]
\item $\displaystyle\lambda_t=\frac{\omega_t(\omega_t^k-1)}{\omega_t-1}\bigl(1+\ii+(1-\ii)\omega_t^k\bigr)$ for $t\neq0$, and $\lambda_0=n-1$;
\item $\spec A(R_n)=\{n-1\}\cup\{-1+\tan\frac{m\pi}n,\ -1-\tan\frac{m\pi}n:\ 1\le m\le k\}$;
\item $\det A(R_n)=(-1)^{k-\lfloor n/4\rfloor}\,k\,2^{k+1}$; in particular $R_n$ is nonsingular.
\end{enumerate}
\end{corollary}

\begin{proof}
(a) Put $G=\sum_{s=1}^k\omega^s=\omega\frac{\omega^k-1}{\omega-1}$. Then $\sum_{s=k+1}^{2k}\omega^s=\omega^kG$, and $-\{1,\dots,k\}=\{k+1,\dots,2k\}$ in $\Z_n$, so $\lambda_t=G\,(1+\ii+(1-\ii)\omega^k)$.

(b) Let $\theta=2\pi t/n$ and $\psi=\pi t/(2n)$. Then $\frac{k\theta}2=\frac{\pi t}2-\psi$, $\frac{(k+1)\theta}2=\frac{\pi t}2+\psi$ and $\frac\theta2=2\psi$. Inserting these into
\[
\sum_{s=1}^k\cos s\theta=\frac{\sin\frac{k\theta}2\cos\frac{(k+1)\theta}2}{\sin\frac\theta2},\qquad
\sum_{s=1}^k\sin s\theta=\frac{\sin\frac{k\theta}2\sin\frac{(k+1)\theta}2}{\sin\frac\theta2}
\]
gives $\lambda_t=-1+\tan\frac{m\pi}{n}$ for $t=2m$, and $\lambda_t=-1-\cot\frac{\pi t}{2n}=-1-\tan\frac{(n-t)\pi}{2n}$ for odd $t$. As $t$ runs over the even and over the odd residues in $\{1,\dots,n-1\}$, the numbers $t/2$ and $(n-t)/2$ each run over $\{1,\dots,k\}$.

(c) By (b), $\det A=(n-1)\prod_{m=1}^k\bigl(1-\tan^2\frac{m\pi}n\bigr)=(n-1)\prod_{m=1}^k\frac{\cos(2m\pi/n)}{\cos^2(m\pi/n)}$. Moreover, $\prod_{m=1}^k\cos\frac{m\pi}n=2^{-k}$, and $\bigl|\prod_{m=1}^k\cos\frac{2m\pi}{n}\bigr|=2^{-k}$ because $\{\min(2m,n-2m):1\le m\le k\}=\{1,\dots,k\}$. The factor $1-\tan^2\frac{m\pi}{n}$ is negative exactly when $m>n/4$, which happens for $k-\lfloor n/4\rfloor$ values of $m$.
\end{proof}

\begin{remark}
Formula (a) is special to $R_n$; for other circulant tournaments one uses Theorem~\ref{thm:circ}. As a check, the identity $\sum_{m=1}^k\tan^2\frac{m\pi}{n}=k(2k+1)=\frac{n(n-1)}2$ recovers $\tr A^2=2n(n-1)$.
\end{remark}

A tournament is \emph{doubly regular} if any two distinct vertices have the same number of common out-neighbours. Reid and Brown \cite{ReidBrown} proved that a doubly regular tournament of order $n$ exists if and only if a skew Hadamard matrix of order $n+1$ exists.

\begin{theorem}\label{thm:dr}
A doubly regular tournament $T$ of order $n$ is regular, $n\equiv3\pmod4$, and
\[
\spec A(T)=\Bigl\{(n-1)^{(1)},\ (-1+\sqrt n)^{((n-1)/2)},\ (-1-\sqrt n)^{((n-1)/2)}\Bigr\},
\]
where exponents denote multiplicities. Conversely, every tournament with this spectrum is doubly regular. In particular $\sum_j|\lambda_j|=(n-1)(1+\sqrt n)$.
\end{theorem}

\begin{proof}
Let every pair of vertices have exactly $a$ common out-neighbours. For a vertex $v$ and an out-neighbour $w$ of $v$, the common out-neighbours of $v$ and $w$ are precisely the out-neighbours of $w$ inside $N^+(v)$. Thus the subtournament on $N^+(v)$ is regular of degree $a$, so $s_v=2a+1$ for every $v$; hence $T$ is regular and $n=4a+3$.

Fix $u\to v$, and let $a,b,c,e$ count the vertices $w\ne u,v$ with ($u\to w$, $v\to w$), ($u\to w$, $w\to v$), ($w\to u$, $v\to w$), ($w\to u$, $w\to v$), respectively. Regularity gives $a+b=b+e=\frac{n-3}2$ and $a+c=\frac{n-1}2$, so $b=\frac{n-3}{2}-a$, $e=a$ and $c=\frac{n-1}2-a$. Therefore
\begin{equation}\label{eq:SSt}
(SS^{\top})_{uv}=(a+e)-(b+c)=4a-n+2 .
\end{equation}
With $a=\frac{n-3}4$ this equals $-1$, so $SS^{\top}=nI-J$ and $S^2=J-nI$. On $\one^\perp$ it follows that $(\ii S)^2=nI$, and since $\tr\ii S=0$ the eigenvalues $\pm\sqrt n$ of $\ii S$ on $\one^\perp$ have equal multiplicity $\frac{n-1}2$. Theorem~\ref{thm:reg} gives the spectrum.

Conversely, suppose $A(T)$ has the stated spectrum. Since $n-1>\sqrt n-1$, $\lambda_1=n-1$ and $T$ is regular by Proposition~\ref{prop:l1}. Theorem~\ref{thm:reg} then shows that $\ii S$ has eigenvalues $\pm\sqrt n$ on $\one^\perp$, so $S^2=J-nI$ and $SS^\top=nI-J$. By \eqref{eq:SSt}, every pair $u\to v$ has $a=\frac{n-3}4$ common out-neighbours.
\end{proof}

\begin{remark}
For the Hermitian adjacency matrix with respect to a primitive sixth root of unity, Akbari et al.\ \cite[Thms.~3.1--3.2]{AALMX} showed that regular tournaments with three distinct eigenvalues correspond to skew Hadamard matrices; Theorem~\ref{thm:dr} is the counterpart for $A$, and the argument is essentially the same. The Paley tournaments ($n=p\equiv3\pmod4$ prime, $\Sigma$ the quadratic residues) are the standard examples.
\end{remark}

\section{Almost regular tournaments and the minimum of \texorpdfstring{$\lambda_1$}{lambda1}}\label{sec:almost}

For odd $n$, Proposition~\ref{prop:l1} shows that $\min_T\lambda_1(T)=n-1$, attained exactly by the regular tournaments. For even $n$ no tournament is regular, and a tournament $T$ is called \emph{almost regular} if every score lies in $\{\frac n2-1,\frac n2\}$, that is, $d\in\{\pm1\}^n$.

\begin{theorem}\label{thm:minl1}
Let $n$ be even. Every $n$-tournament satisfies
\[
\lambda_1(T)\ \ge\ \tfrac12\Bigl(n-2+\sqrt{n^2+4}\Bigr),\qquad \lambda_n(T)\le\tfrac12\Bigl(n-2-\sqrt{n^2+4}\Bigr).
\]
Equality holds in the first inequality if and only if $T$ is almost regular and $Sd=-\one$. Such tournaments exist if and only if $n\equiv2\pmod4$. Consequently, for $n\equiv2\pmod4$ the minimum of $\lambda_1$ over all $n$-tournaments equals $\frac12(n-2+\sqrt{n^2+4})$, while for $n\equiv0\pmod4$ the inequality is strict.
\end{theorem}

\begin{proof}
For even $n$ every $d_p$ is odd, so $|d|^2\ge n$, and the right-hand side of \eqref{eq:l1bound} increases with $|d|^2$. Equality therefore requires $|d|^2=n$, i.e.\ almost regularity, together with $Sd=-\one$ (Proposition~\ref{prop:l1}).

Assume these conditions, and let $P=\{p:d_p=1\}$ and $Q=\{p:d_p=-1\}$; then $|P|=|Q|=n/2$ because $\one^\top d=0$. For a vertex $p$ write $\sigma_p^{P}=\sum_{q\in P}s_{pq}$ and $\sigma_p^Q=\sum_{q\in Q}s_{pq}$. Then $d_p=\sigma_p^P+\sigma_p^Q$ and $(Sd)_p=\sigma_p^P-\sigma_p^Q=2\sigma_p^P-d_p$. The condition $(Sd)_p=-1$ gives $\sigma_p^P=0$ for $p\in P$, so the subtournament on $P$ is regular and $|P|=n/2$ is odd.

Conversely, let $h=n/2$ be odd, take $P=\{p_1,\dots,p_h\}$ and $Q=\{q_1,\dots,q_h\}$, let $T[P]$ and $T[Q]$ be copies of the rotational tournament $R_h$, and put $p_i\to q_j$ if $j-i\in\{0,1,\dots,\frac{h-1}2\}\pmod h$ and $q_j\to p_i$ otherwise. Each $p_i$ beats $\frac{h+1}2$ vertices of $Q$, so $s_{p_i}=\frac{h-1}2+\frac{h+1}2=h$ and $d_{p_i}=1$; each $q_j$ beats $\frac{h-1}2$ vertices of $P$, so $s_{q_j}=h-1$ and $d_{q_j}=-1$. For $p\in P$ one has $\sigma^P_p=0$, so $(Sd)_p=-1$. For $q\in Q$ one has $\sigma_q^P=\frac{h-1}2-\frac{h+1}2=-1$, so $(Sd)_q=-2+1=-1$.
\end{proof}

When $n\equiv0\pmod4$ the problem remains open in general, but the following observation reduces it to almost regular tournaments as soon as one of them is good enough. If $T$ is not almost regular, some $|d_p|\ge3$, so $|d|^2\ge n+8$ and \eqref{eq:l1bound} gives
\begin{equation}\label{eq:nonAR}
\lambda_1(T)\ \ge\ \tfrac12\Bigl(n-2+\sqrt{n^2+4+32/n}\Bigr).
\end{equation}

\begin{proposition}\label{prop:n4}
The minimum of $\lambda_1$ over all $4$-tournaments is $\sqrt{6+2\sqrt6}\approx3.30136$, attained only by the simple upset tournament $U_4$.
\end{proposition}

\begin{proof}
The only almost regular $4$-tournament, up to isomorphism, is $U_4$, with score sequence $(2,2,1,1)$. By Theorem~\ref{thm:upset} below,
\[
\chi_{U_4}(\lambda)=\lambda^4-12\lambda^2+12,
\]
whose largest root is $\sqrt{6+2\sqrt6}$. Every other $4$-tournament satisfies $\lambda_1\ge1+\sqrt7\approx3.6458$ by \eqref{eq:nonAR}.
\end{proof}

\begin{remark}[$n=8$]\label{rem:n8}
There are $3\,230\,080$ labelled almost regular $8$-tournaments. Computing all their spectra shows that the smallest value of $\lambda_1$ among them is $7.1310776\ldots$, the largest root of the irreducible polynomial
\[
\lambda^8-56\lambda^6-64\lambda^5+648\lambda^4+768\lambda^3-1824\lambda^2-768\lambda+1168 .
\]
It is attained by a single tournament up to isomorphism, which is self-converse and has trivial automorphism group. Since \eqref{eq:nonAR} gives $\lambda_1\ge3+3\sqrt2\approx7.2426$ for all other $8$-tournaments, $7.1310776\ldots$ is the minimum of $\lambda_1$ over all $8$-tournaments. It lies strictly above the bound $3+\sqrt{17}\approx7.1231$ of Theorem~\ref{thm:minl1}.
\end{remark}

\begin{remark}\label{rem:almost}
It is tempting to guess that $n-1\pm\sqrt{n^2+1}$ are eigenvalues of every almost regular tournament. This already fails for $n=2$ (spectrum $\pm\sqrt2$) and for $n=4$ (Proposition~\ref{prop:n4}). The correct statement is Theorem~\ref{thm:minl1}: the numbers $\frac12(n-2\pm\sqrt{n^2+4})$ bound $\lambda_1$ from below and $\lambda_n$ from above, and both are eigenvalues whenever $Sd=-\one$, because $\operatorname{span}\{\one,d\}$ is then invariant. Among almost regular tournaments with $n\le6$, an exhaustive check shows that they are eigenvalues only in that case.
\end{remark}

\section{The simple upset tournament}\label{sec:upset}

\begin{definition}
For $n\ge3$ the \emph{simple upset tournament} $U_n$ is obtained from $T_n$ by reversing the arc between the first and the last vertex: $i\to j$ for $i<j$ with $(i,j)\ne(1,n)$, and $n\to1$. Its score sequence is $(n-2,n-2,n-3,\dots,2,1,1)$, $U_3$ is the directed triangle, and $U_4$ is the almost regular $4$-tournament.
\end{definition}

\begin{theorem}\label{thm:upset}
For real $\lambda$ and $z=\lambda+1+\ii$,
\[
\chi_{U_n}(\lambda)=-\Imag\Bigl[z^{n-2}\bigl(\lambda^2(1-\ii)+4\lambda+2\ii-6\bigr)\Bigr]
=\chi_{T_n}(\lambda)+8\,\Imag(z^{n-2}).
\]
Thus the eigenvalues of $A(U_n)$ are exactly the real solutions of $\Imag[z^{n-2}(\lambda^2(1-\ii)+4\lambda+2\ii-6)]=0$.
\end{theorem}

\begin{proof}
Order the vertices as $1$, then $2,\dots,n-1$, then $n$, and let $B=A(T_{n-2})$. Then
\[
A(U_n)=\begin{pmatrix}0&\alpha\one^{\top}&\beta\\ \beta\one&B&\alpha\one\\ \alpha&\beta\one^{\top}&0\end{pmatrix}.
\]
For $\lambda\notin\spec B$ put $\varphi=\one^{\top}(\lambda I-B)^{-1}\one$. The Schur complement of $\lambda I-B$ in $\lambda I-A(U_n)$ is
\[
\begin{pmatrix}\lambda-\alpha\beta\varphi&-\beta-\alpha^2\varphi\\-\alpha-\beta^2\varphi&\lambda-\alpha\beta\varphi\end{pmatrix},
\]
whose determinant is $(\lambda-2\varphi)^2-\bigl(2+(\alpha^3+\beta^3)\varphi+4\varphi^2\bigr)=\lambda^2-2-4(\lambda-1)\varphi$, using $\alpha\beta=2$ and $\alpha^3+\beta^3=-4$. Hence
\[
\chi_{U_n}=(\lambda^2-2)\,\chi_{T_{n-2}}-4(\lambda-1)\,\one^{\top}\adj(\lambda I-B)\one .
\]
Both sides are polynomials, so the identity holds for all $\lambda$. Insert Theorem~\ref{thm:trans}(a) with $m=n-2$ and use $\Imag[(1-\ii)z^m]=\Imag z^m-\Real z^m$; collecting terms gives $\chi_{U_n}=-\Imag[z^m c]$ with $c=(\lambda^2+4\lambda-6)+\ii(2-\lambda^2)$. The second form follows from $(1-\ii)z^2=\lambda^2(1-\ii)+4\lambda+2\ii+2$, i.e.\ $c=(1-\ii)z^2-8$.
\end{proof}

\begin{corollary}\label{cor:upsetroots}
The numbers $-1+\sqrt3$ and $-1-\sqrt3$ are eigenvalues of $A(U_n)$ if and only if $n\equiv3\pmod 6$; in particular, one of them is an eigenvalue exactly when the other is.
\end{corollary}

\begin{proof}
Let $\lambda^2+2\lambda-2=0$. Then $c=2\bigl((1+\ii)\lambda-2\bigr)$. For $\lambda=-1+\sqrt3$ one has $z=2e^{\ii\pi/6}$ and $(1+\ii)\lambda-2=2(\sqrt3-1)e^{5\ii\pi/6}$, so $z^{n-2}c=2^{n}(\sqrt3-1)e^{\ii(n+3)\pi/6}$, which is real if and only if $6\mid n+3$. For $\lambda=-1-\sqrt3$ one has $z=2e^{5\ii\pi/6}$ and $(1+\ii)\lambda-2=2(1+\sqrt3)e^{7\ii\pi/6}$; the argument of $z^{n-2}c$ is $\frac{(5n-3)\pi}6$, which is a multiple of $\pi$ if and only if $6\mid 5n-3$, i.e.\ $n\equiv3\pmod6$.
\end{proof}

\begin{proposition}\label{prop:upsetdet}
\[
\det A(U_n)=(-1)^n\,2^{n/2}\Bigl(3\sin\frac{(n-2)\pi}4-\cos\frac{(n-2)\pi}4\Bigr)\ne0 .
\]
Explicitly, $|\det A(U_n)|$ equals $3\cdot2^{n/2}$, $2^{n/2}$, $2^{(n+1)/2}$ or $2^{(n+3)/2}$ according as $n\equiv0,2,3$ or $1\pmod4$.
\end{proposition}

\begin{proof}
At $\lambda=0$ one has $c=-6+2\ii$ and $z=\sqrt2\,e^{\ii\pi/4}$, so $\chi_{U_n}(0)=2^{n/2}\bigl(3\sin\frac{(n-2)\pi}{4}-\cos\frac{(n-2)\pi}{4}\bigr)$, and $\det A=(-1)^n\chi_{U_n}(0)$. As $\frac{(n-2)\pi}4$ runs through $\frac\pi4\Z$, the bracket takes the values $-1,\sqrt2,3,2\sqrt2,1,-\sqrt2,-3,-2\sqrt2$, never $0$.
\end{proof}

\begin{remark}
Reversing the arc between $1$ and $n$ is a rank-two perturbation of $A(T_n)$. Reversing the arc between two other vertices $i<j$ can be handled by the same Schur complement method, now with three transitive blocks, and gives a family $U_n(i,j)$ that interpolates between $T_n$ and $U_n=U_n(1,n)$. Since $U_n$ is strong, none of the rotations of Corollary~\ref{cor:rotate} applies to it.
\end{remark}

\section{Switching and cospectral tournaments}\label{sec:cospec}

Recall that the strong components $C_1,\dots,C_m$ of a tournament can be ordered so that $C_i\dom C_j$ for $i<j$ \cite{Moon}. Write $T=C_1\dom C_2\dom\dots\dom C_m$.

\begin{corollary}\label{cor:rotate}
If $T=C_1\dom\dots\dom C_m$, then for every $k$ the tournament
\[
C_{k+1}\dom\dots\dom C_m\dom C_1\dom\dots\dom C_k
\]
is cospectral with $T$. Thus $\spec A(T)$ depends only on the strong components and their cyclic order.
\end{corollary}

\begin{proof}
Apply Proposition~\ref{prop:switch} with $X=C_1\cup\dots\cup C_k$.
\end{proof}

This is the analogue, for $A$, of the switching operations for Hermitian adjacency matrices studied by Guo and Mohar \cite{GuoMohar}, and of the classical $\pm1$ switching for $S$. The difference is that for $S$ every vertex partition gives a switching, while for $A$ only dominating cuts do (Proposition~\ref{prop:switch}).

\begin{example}\label{ex:cospec}
Let $C$ be a directed triangle and let $v,w$ be two further vertices. The tournaments
\[
C\dom v\dom w,\qquad v\dom C\dom w,\qquad v\dom w\dom C
\]
are cospectral by Corollary~\ref{cor:rotate}. Their score sequences are $(3,3,3,1,0)$, $(4,2,2,2,0)$ and $(4,3,1,1,1)$, so no two of them are isomorphic. The first and the third are converses of each other, but the second is neither isomorphic nor converse to either of them. Hence cospectrality for $A$ is not explained by isomorphism and reversal alone, and the spectrum does not determine the score sequence.
\end{example}

For small orders, spectra were compared with the orbits of isomorphism classes under reversal and the rotations of Corollary~\ref{cor:rotate}. For $n=3,4,5$ the numbers of orbits ($2$, $3$ and $9$) equal the numbers of distinct spectra, so two tournaments of order at most $5$ are cospectral if and only if they are related by these operations. For $n=6$ the $56$ isomorphism classes form $32$ orbits but give only $28$ distinct spectra. For example, the strong tournament obtained from $T_6$ by reversing the arcs $1\to4$ and $3\to6$ is cospectral with the tournament obtained from $T_6$ by reversing $1\to4$ and $2\to5$, which has a sink; their common characteristic polynomial is $(\lambda^2+2\lambda-6)(\lambda^4-2\lambda^3-20\lambda^2-20\lambda+4)$. In particular, strong connectivity is not determined by the spectrum.

\section{The largest eigenvalue}\label{sec:extremal}

Let $M_n=\max\{\lambda_1(T): T\text{ an $n$-tournament}\}$. By Theorem~\ref{thm:trans}, $M_n\ge\lambda_1(T_n)=\cot\frac{\pi}{4n}-1$. A simple upper bound comes from comparing $A$ with its entrywise modulus.

\begin{proposition}\label{prop:upper}
For every tournament on $n\ge3$ vertices, $|\lambda_j(T)|<\sqrt2\,(n-1)$ for all $j$. Consequently
\[
\frac4\pi\ \le\ \liminf_{n\to\infty}\frac{M_n}{n}\ \le\ \limsup_{n\to\infty}\frac{M_n}{n}\ \le\ \sqrt2 .
\]
\end{proposition}

\begin{proof}
For a unit vector $x$ with $Ax=\lambda x$ write $x_p=r_pe^{\ii\phi_p}$. Then
\[
|\lambda|=\Bigl|\sum_{p\ne q}\bar x_pa_{pq}x_q\Bigr|\le\sqrt2\sum_{p\ne q}r_pr_q=\sqrt2\,r^{\top}(J-I)r\le\sqrt2\,(n-1).
\]
Equality would force $r=\one/\sqrt n$ and would require all the terms $\bar x_pa_{pq}x_q$ to have a common argument $\gamma\in\{0,\pi\}$, that is, $\arg a_{pq}\equiv\phi_p-\phi_q+\gamma\pmod{2\pi}$ for all $p\ne q$. Summing over the three ordered pairs $(p,q),(q,r),(r,p)$ of any three vertices, the left-hand sides add up to an odd multiple of $\pi/4$ while the right-hand sides add up to $3\gamma\in\{0,3\pi\}$ modulo $2\pi$, a contradiction. The asymptotic statement uses Theorem~\ref{thm:trans}(b).
\end{proof}

For a unit vector $x\in\mathbb C^n$ one has
\[
x^*Ax=|\one^{\top}x|^2-1-2\sum_{p<q}s_{pq}\,\Imag(\bar x_px_q),
\]
which leads to a variational description of $M_n$.

\begin{proposition}\label{prop:var}
Let $F(x)=|\one^{\top}x|^2-1+2\sum_{p<q}|\Imag(\bar x_px_q)|$. Then $M_n=\max_{|x|=1}F(x)$. If $T$ attains $M_n$ and $x$ is a top eigenvector of $A(T)$, then $s_{pq}\Imag(\bar x_px_q)\le0$ for all $p<q$; in other words, $T$ is consistent with the orientation induced by the arguments of the entries of $x$.
\end{proposition}

\begin{proof}
For fixed $x$, the maximum of $x^*A(T)x$ over all tournaments is obtained by choosing each $s_{pq}=-\operatorname{sgn}\Imag(\bar x_px_q)$ independently (either choice when the imaginary part vanishes), and this maximum equals $F(x)$. Taking the maximum over $x$ as well gives $M_n=\max_xF(x)$. If $s_{pq}\Imag(\bar x_px_q)>0$ for some pair, reversing that arc produces $T'$ with $\lambda_1(T')\ge x^*A(T')x>x^*A(T)x=M_n$, which is impossible.
\end{proof}

Writing $x_p=r_pe^{\ii\phi_p}$ with $r_p\ge0$ gives
\[
F(x)+1=\sum_{p,q}r_pr_q\,h(\phi_p-\phi_q),\qquad h(\delta)=\cos\delta+|\sin\delta|=\sqrt2\cos\bigl(|\delta|-\tfrac\pi4\bigr)\quad(|\delta|\le\pi).
\]
Hence $M_n+1$ is the maximum, over $\phi\in(\mathbb R/2\pi\Z)^n$ and over unit vectors $r\ge0$, of $r^{\top}H(\phi)r$, where $H(\phi)=[h(\phi_p-\phi_q)]$. Since $H(\phi)$ may have negative entries, the inner maximum can be smaller than the largest eigenvalue of $H(\phi)$, so a priori $M_n+1\le\max_\phi\lambda_{\max}(H(\phi))$. Numerically the two sides agree for $n\le7$, but no proof of equality is known in general.

There is also a geometric reading. If the arguments $\phi_p$ lie in an open half-plane and are sorted in increasing order, then $2\sum_{p<q}|\Imag\bar x_px_q|=4\,\mathrm{Area}(P_x)$, where $P_x$ is the convex polygon with consecutive edge vectors $x_1,\dots,x_n$, closed by the chord $-\sum_px_p$. This is the type of quantity controlled by Pick's inequality in \cite{GKS}.

By Proposition~\ref{prop:transvec}, the maximiser of $F$ associated with $T_n$ is $x^\star=n^{-1/2}(\zeta^q)_{q=1}^n$ with $\zeta=e^{-\ii\pi/(2n)}$: all moduli are equal and the arguments are equally spaced in an arc of length $\frac{(n-1)\pi}{2n}$. The following conjecture says that nothing does better.

\begin{conjecture}\label{conj:ext}
For every $n$-tournament $T$, $\lambda_1(T)\le\lambda_1(T_n)=\cot\frac{\pi}{4n}-1$, with equality if and only if $T$ is transitive. Equivalently, $F(x)\le F(x^\star)$ for every unit vector $x\in\mathbb C^n$.
\end{conjecture}

\emph{Evidence.} An exhaustive computation over all labelled tournaments with $n\le7$ gives $M_n=\cot\frac\pi{4n}-1$, attained by exactly $n!$ labelled tournaments, namely the transitive ones (Table~\ref{tab:comp}). For larger $n$, the following ascent procedure was applied. Given $x$, let $T_x$ be the tournament induced by the arguments of $x$ (as in the proof of Proposition~\ref{prop:var}) and replace $x$ by a top eigenvector $x'$ of $A(T_x)$. Then
\[
F(x)=x^*A(T_x)x\le\lambda_1(T_x)=x'^*A(T_x)x'\le F(x'),
\]
so $F$ never decreases, and the procedure stops at a tournament that is consistent with its own top eigenvector. Starting from $300$ random vectors for each $n\le16$, the largest value reached agreed with $\cot\frac\pi{4n}-1$ to within $10^{-13}$, the limiting tournament was transitive, and the limiting vector had all moduli equal to $n^{-1/2}$. This is numerical evidence only.

\emph{A possible strategy.} By Proposition~\ref{prop:var} it would suffice to show that some maximiser of $F$ has all its arguments in an open half-plane, since the induced tournament is then transitive. One could try to combine a Pick-type inequality \cite{GKS} for the polygon $P_x$ with an uncrossing argument for configurations of arguments that wind around the origin.

\begin{remark}
The conjecture is about the largest eigenvalue, not the spectral radius. For the spectral radius the equality case would fail already for $n=3$: the directed triangle has spectrum $\{2,-1\pm\sqrt3\}$ and hence spectral radius $1+\sqrt3=\lambda_1(T_3)$.
\end{remark}

\section{Computations}\label{sec:comp}

\begin{table}[h]
\centering
\begin{tabular}{crrrrrr}
\toprule
$n$ & $2^{\binom n2}$ & $\max\lambda_1$ & $\cot\frac{\pi}{4n}-1$ & \#attaining & $\min\lambda_1$ & \#singular\\
\midrule
2 & 2 & 1.4142 & 1.4142 & 2 & 1.4142 & 0\\
3 & 8 & 2.7321 & 2.7321 & 6 & 2.0000 & 0\\
4 & 64 & 4.0273 & 4.0273 & 24 & 3.3014 & 0\\
5 & 1024 & 5.3138 & 5.3138 & 120 & 4.0000 & 240\\
6 & 32768 & 6.5958 & 6.5958 & 720 & 5.1623 & 0\\
7 & 2097152 & 7.8752 & 7.8752 & 5040 & 6.0000 & 0\\
\bottomrule
\end{tabular}
\caption{Exhaustive computation over all labelled tournaments of order $n\le7$. The column ``\#attaining'' counts the tournaments with $\lambda_1=\cot\frac{\pi}{4n}-1$; it equals $n!$ in every case. The values of $\min\lambda_1$ agree with Proposition~\ref{prop:l1}, Theorem~\ref{thm:minl1} and Proposition~\ref{prop:n4}.}\label{tab:comp}
\end{table}

All closed formulas in this paper were also compared with direct numerical computation of eigenvalues and determinants: transitive tournaments for $n\le25$ (including the eigenvectors of Proposition~\ref{prop:transvec}), rotational tournaments for $n\le23$, Paley tournaments of prime order up to $43$, random circulant tournaments up to order $15$, simple upset tournaments for $n\le29$, and the extremal tournaments of Theorem~\ref{thm:minl1} up to order $22$. The $2$-adic valuations of Theorem~\ref{thm:det} were confirmed for every tournament with $n\le7$. The code is available as supplementary material and runs in under a minute on a laptop.

\subsection*{Data availability}
The Python code used for all computations is provided as supplementary material.

\subsection*{Declaration}
The author confirms that this manuscript is original, has not been published previously, and is not under consideration elsewhere.

\subsection*{Acknowledgements}
The author thanks anonymous referees for helpful comments and suggestions, and expresses special gratitude to the late Prof.~R.~B.~Bapat for his guidance. ChatGPT (OpenAI) was used for assistance with Python code related to the computations and for paraphrasing and language polishing. Any remaining errors are the sole responsibility of the author.

\subsection*{Funding}
The author received no financial support for the research, authorship, and/or publication of this article.

\subsection*{Conflict of interest}
The author declares that there is no conflict of interest.


\begin{thebibliography}{99}

\bibitem{AALMX} S.~Akbari, J.~Aloni, M.~Levit, B.~Mohar, S.~Xia, \emph{Hermitian adjacency matrices with at most three distinct eigenvalues}, preprint, arXiv:2503.13781 (2025).

\bibitem{Davis} P.~J.~Davis, \emph{Circulant Matrices}, Wiley, New York, 1979.

\bibitem{GKS} D.~A.~Gregory, S.~J.~Kirkland, B.~L.~Shader, \emph{Pick's inequality and tournaments}, Linear Algebra Appl. \textbf{186} (1993), 15--36.

\bibitem{GKLV} A.~Grzesik, D.~Kr\'al', L.~M.~Lov\'asz, J.~Volec, \emph{Cycles of a given length in tournaments}, J. Combin. Theory Ser. B (2023); arXiv:2008.06577.

\bibitem{GuoMohar} K.~Guo, B.~Mohar, \emph{Hermitian adjacency matrix of digraphs and mixed graphs}, J. Graph Theory \textbf{85} (2017), 217--248.

\bibitem{HJ} R.~A.~Horn, C.~R.~Johnson, \emph{Matrix Analysis}, 2nd ed., Cambridge University Press, Cambridge, 2013.

\bibitem{LiuLi} J.~Liu, X.~Li, \emph{Hermitian-adjacency matrices and Hermitian energies of mixed graphs}, Linear Algebra Appl. \textbf{466} (2015), 182--207.

\bibitem{Mohar20} B.~Mohar, \emph{A new kind of Hermitian matrices for digraphs}, Linear Algebra Appl. \textbf{584} (2020), 343--352.

\bibitem{SahooCAD} G.~Sahoo, \emph{Complex adjacency spectra of digraphs}, Linear Multilinear Algebra \textbf{69} (2021), no.~2, 193--207.

\bibitem{BarikSahooMulti} S.~Barik, G.~Sahoo, \emph{A new matrix representation of multidigraphs}, AKCE Int. J. Graphs Comb. \textbf{17} (2020), no.~1, 466--479.

\bibitem{Moon} J.~W.~Moon, \emph{Topics on Tournaments}, Holt, Rinehart and Winston, New York, 1968.

\bibitem{Reff} N.~Reff, \emph{Spectral properties of complex unit gain graphs}, Linear Algebra Appl. \textbf{436} (2012), 3165--3176.

\bibitem{ReidBrown} K.~B.~Reid, E.~Brown, \emph{Doubly regular tournaments are equivalent to skew Hadamard matrices}, J. Combin. Theory Ser. A \textbf{12} (1972), 332--338.

\end{thebibliography}
\end{document}